\documentclass[11pt,twoside]{article}
\usepackage{authblk}
\usepackage[scaled=0.8]{DejaVuSansMono}
\usepackage{emptypage}
\usepackage[a4paper,marginratio={5:5,5:7},width=147mm]{geometry}
\usepackage[T2A,T1]{fontenc}
\usepackage[utf8x]{inputenc}
\usepackage[english]{babel}

\usepackage{fancyhdr}
\newcommand{\maybebf}{}

\fancypagestyle{plain}{%
    \fancyhf{}%
    \fancyfoot[C]{\maybebf \thepage}
    
}
\fancypagestyle{intro}{
    \renewcommand{\sectionmark}[1]{\markboth{##1}{}}
    \fancyhf{}
    \fancyhead[LE,RO]{\leftmark}
    \fancyfoot[C]{\maybebf \thepage}

}

\renewcommand{\sectionmark}[1]{%
  \markboth{%
    \ifnum\value{section}>0
      \maybebf{\thesection.}\space
    \fi
    #1%
  }{%
    \ifnum\value{subsection}=0
            \thesection. #1
        \fi%
  }%
}
\renewcommand{\subsectionmark}[1]{%
    \markright{%
        \ifnum\value{subsection}>0
            \thesubsection. #1
        \fi%
    }%
}
\usepackage{amsmath}
\usepackage{amssymb}
\usepackage{amsthm}
\usepackage{mathtools}
\usepackage[final]{microtype}
\usepackage{tikz}
\usepackage{parskip}
\usetikzlibrary{arrows.meta,arrows,decorations.pathmorphing,shapes,quotes,positioning}
\usepackage{float}
\usepackage{enumitem}
\usepackage{booktabs}
\usepackage{multirow}
\usepackage{siunitx}
\usepackage{diagbox}
\usepackage{comment}
\usepackage{import}
\usepackage{xcolor}

\definecolor{zg}{gray}{0.6}

\usepackage{csquotes}
\usepackage[unicode]{hyperref}

\definecolor{hlinkcol}{HTML}{A00000}
\definecolor{hcitecol}{HTML}{308030}
\hypersetup{
    colorlinks,
    linkcolor={teal!100!black},
    citecolor={green!50!black},
    urlcolor={blue!0!black}
}
\usepackage[hyphenbreaks]{breakurl}

\theoremstyle{plain}
\newtheorem{thm}{Theorem}[section]
\newcommand{\thistheoremname}{}
\newtheorem{genericthm}[thm]{\thistheoremname}

\newtheorem*{genericthm*}{\thistheoremname}
\newenvironment{namedthm*}[1]
  {\renewcommand{\thistheoremname}{#1}%
   \begin{genericthm*}}
  {\end{genericthm*}}

\newtheorem{prop}[thm]{Proposition}
\newtheorem{lemma}[thm]{Lemma}
\newtheorem{cor}[thm]{Corollary}

\newtheorem*{thm*}{Theorem}
\newtheorem*{lemma*}{Lemma}
\newtheorem*{prop*}{Proposition}
\newtheorem*{conj*}{Conjecture}
\newtheorem*{cor*}{Corollary}

\theoremstyle{definition}

\newtheorem*{defin*}{Definition}

\theoremstyle{remark}
\newtheorem{remark}[thm]{Remark}

\counterwithin{figure}{section}
\counterwithin{table}{section}

\newcommand{\ZZ}{\mathbb Z}
\newcommand{\QQ}{\mathbb Q}

\newcommand{\HH}{\mathbb H}
\newcommand{\FF}{\mathbb F}

\newcommand{\D}{\mathcal D}
\newcommand{\Z}{\mathbb Z}

\newcommand{\Q}{\mathbb Q}

\DeclareMathOperator{\rk}{rk}

\DeclareMathOperator{\diag}{diag}

\DeclareMathOperator{\covol}{covol}

\usepackage[doi=false,isbn=false,
maxbibnames=99,backend=biber,style=numeric,sorting=nyt,datamodel=ext-eprint]{biblatex}
\DeclareFieldFormat{mrnumber}{MR#1}
\DeclareFieldFormat{zbl}{Zbl\space#1}
\renewbibmacro*{eprint}{%
  \printfield{mrnumber}%
  \newunit\newblock
  \printfield{zbl}%
  \newunit\newblock
  \iffieldundef{eprinttype}
    {\printfield{eprint}}
    {\printfield[eprint:\strfield{eprinttype}]{eprint}}}

\author{Jacopo G. Chen\thanks{Shanghai Institute for Mathematics and Interdisciplinary Sciences (SIMIS), Shanghai 200433, China; Research Institute of Intelligent Complex Systems, Fudan University, Shanghai 200433, China}}
\title{The $\FF_p$-Singer conjecture for hyperbolic manifolds}
\date{}
\begin{document}
\maketitle \vspace{-7ex}
\begin{center}
\href{mailto:jacopo.chen@simis.cn}{\texttt{jacopo.chen@simis.cn}}
\end{center}

\begingroup
\centering\small
\textbf{Abstract}\par\smallskip
\begin{minipage}{\dimexpr\paperwidth-9.7cm}
For residually finite rationally solvable (RFRS) groups, Jaikin-Zapirain's existence theorem for Hughes-free division rings allows one to define analogs of the $L^2$-Betti numbers over any field.
We prove that for a complete finite-volume hyperbolic
manifold with virtually RFRS fundamental group, such
$\FF$-$L^2$-Betti numbers vanish outside the middle
dimension for every field $\FF$. This extends a
classical result of Dodziuk to positive characteristic.
The main ingredient is a proportionality theorem for
$\FF$-$L^2$-Betti numbers under measure equivalence.
\end{minipage}
\par\endgroup

\section{Introduction}
According to a construction of Jaikin-Zapirain~\cite{JZ}, the $L^2$-Betti numbers of a $G$-CW complex admit analogs in arbitrary characteristic, provided that the group $G$ is residually finite rationally solvable (RFRS). Here, we recall that a group $G$ is RFRS~\cite[Definition~2.1]{Agol} if it admits a residual chain of finite-index normal subgroups
\begin{equation}
     G = H_0 \ge H_1 \ge \dots \ge H_k \ge \dots, \quad \bigcap_{i \ge 0} H_i = \{1\},
\end{equation}
such that for all $i$, $H_{i+1}$ contains the kernel of the natural
map $H_i\to H_1(H_i;\QQ)$.

Let $\FF$ be a field. By Jaikin-Zapirain~\cite[Corollary~1.3]{JZ},
the group algebra $\FF G$ of a RFRS group $G$ admits
a Hughes-free division ring of fractions $D_G=\D_{\FF G}$,
unique up to $\FF G$-isomorphism by Hughes~\cite{Hughes}.
Now, let $X$ be a finite connected CW complex with virtually
RFRS fundamental group $\Gamma$, and choose a finite-index
RFRS subgroup $G\le\Gamma$. Following Avramidi and Lück~\cite{AL}, we define the
$\FF$-$L^2$-Betti numbers of $X$ by
\begin{equation}\label{eq:F-L2-betti}
 b_j^{(2)}(X;\FF)\coloneqq
 \frac{\dim_{D_G}H_j\big(
 D_G\otimes_{\FF G}C_*(\widetilde X;\FF)
 \big)}{[\Gamma:G]}.    
\end{equation}

These numbers are independent of the choice of $G$ and
multiplicative under finite covers
\cite[Theorem~3.10 and Remark~3.11]{AL}.
Moreover, they depend only on the characteristic of $\FF$
and agree in characteristic zero with the classical
$L^2$-Betti numbers \cite[Lemma~3.9(iii)]{AL}.

If $X$ is aspherical, as is the case for the classifying space $B\Gamma$, we also write
$b_j^{(2)}(\Gamma;\FF)=b_j^{(2)}(X;\FF)$.
For finite-volume hyperbolic manifolds we use a finite
CW model obtained by cusp truncation if necessary.

As part of his program on virtual fibering,
Kielak~\cite[Conjecture~4.10]{kielak-conj} conjectured the
vanishing in all degrees of these $L^2$-Betti numbers
for odd-dimensional finite-volume hyperbolic manifolds
with RFRS fundamental group.
Fisher~\cite[Conjecture~B.2]{FisThesis} formulated the
$\FF_p$-Singer conjecture for lattices in $\mathrm{SO}(n,1)$
in all dimensions. Our main result is intermediate
in scope between the two conjectures.

\begin{thm}\label{main}
Let $M=\Gamma\backslash\HH^n$ be a
complete finite-volume hyperbolic manifold with $\Gamma$ virtually RFRS,
$n\ge 1$, and let $\FF$ be any field. Then
\[
 b_j^{(2)}(M;\FF)
 =\begin{cases}
  0 & 2j\ne n,\\
  (-1)^j\chi(M) & 2j=n .
 \end{cases}
\]
\end{thm}

The classical Singer conjecture predicts that the ordinary
$L^2$-Betti numbers of a closed aspherical manifold vanish outside
the middle dimension. For closed hyperbolic manifolds this follows
from Dodziuk's computation of $L^2$-harmonic forms on $\HH^n$
\cite{Dod}. Gaboriau's proportionality theorem
\cite[Corollary~0.2]{Gab} extends the conclusion to finite volume.

For each fixed $M$ as in Theorem~\ref{main}, the same vanishing
over $\FF_p$ follows for all but finitely many primes $p$ from
the comparison theorem of Avramidi and Lück
\cite[Theorem~4.26(ii)]{AL}. Indeed, after passing to a finite cover
we may assume that $\Gamma$ is RFRS. By Okun and Schreve
\cite[Theorem~6.3]{OS}, it is then residually (virtually abelian
and locally indicable), hence residually (amenable and locally
indicable).

For $p=2$, a recent preprint of Choi \cite[Theorem~1.1]{Choi}
establishes the vanishing for closed aspherical manifolds whose
fundamental groups virtually embed in right-angled Artin groups.
For every odd prime $p$, Avramidi, Okun and Schreve
\cite[Theorem~C(1) and Corollary~4.1]{AOS} construct closed aspherical
counterexamples even within this class.

The main ingredient in our proof is a proportionality theorem
under measure equivalence, which may be of independent interest.

Recall that a \emph{measure equivalence coupling} of two
countable groups $G,L$ is a standard measure space $(\Omega,\mu)$
equipped with commuting measure-preserving actions of $G$ and $L$,
each admitting a measurable fundamental domain of finite
positive measure. Here the translates of each fundamental domain by the corresponding group partition $\Omega$ modulo null sets.

\begin{thm}\label{ME}
Let $G,L$ be virtually RFRS groups admitting finite classifying
spaces. Suppose that at least one of them virtually embeds
in a right-angled Artin group (RAAG).
Let $(\Omega,\mu)$ be a measure equivalence coupling of $G,L$,
with fundamental domains $X$ for $G$ and $Y$ for $L$.
Then, for every field $\FF$ and every $j\geq0$,
\[
 \frac{b_j^{(2)}(G;\FF)}{\mu(X)}
 =
 \frac{b_j^{(2)}(L;\FF)}{\mu(Y)}.
\]
\end{thm}

We proceed to apply Theorem~\ref{ME} by comparing each hyperbolic lattice under consideration with a fixed arithmetic lattice of simplest type in the same dimension; the latter supplies the required virtual embedding in a RAAG. As a consequence, we obtain:

\begin{prop}\label{prop}
For every torsion-free virtually RFRS lattice
$\Gamma<\operatorname{Isom}(\HH^n)$, $n\ge2$, the ratio
$b_j^{(2)}(\Gamma;\FF)/\covol(\Gamma)$ depends only on
$n$, $j$, and the field $\FF$.
\end{prop}

In Section~\ref{sec:geom} we deduce Theorem~\ref{main} from
Theorem~\ref{ME}. In each odd dimension at least three,
we use a result of Goel's recent preprint~\cite{Goel}
on Dirichlet $L$-values to exhibit two arithmetic lattices
with irrational covolume ratio. Since the $\FF$-$L^2$-Betti
numbers are rational, the proportionality constant in
Proposition~\ref{prop} must vanish. In even dimensions,
a result of Avramidi--Okun--Schreve \cite[Corollary~10.5]{AOS}
reduces vanishing above the middle dimension for closed
arithmetic hyperbolic manifolds of simplest type to the
odd-dimensional case. Poincaré duality and
Proposition~\ref{prop} then give vanishing outside the
middle dimension in general.

The proof of Theorem~\ref{ME} occupies the next three
sections. In Section~\ref{sec:recognition} we give a criterion,
in terms of finite coset actions of a RFRS group $G$,
for a Sylvester rank to recover matrix ranks over $D_G$
up to normalization. In Section~\ref{sec:construction} we
associate to a measure-preserving action of a subgroup
of a RAAG a regular algebra whose rank records the
measures of measurable sets.

In Section~\ref{sec:comparison} we construct two projective
resolutions of the same module over an algebra associated
to the coupling. The construction of
Section~\ref{sec:construction}, applied to one of the two
groups, provides a rank on this common algebra.
Augmenting the coupling by the profinite completions of
both groups supplies the finite coset actions needed to
identify the ranks on both sides. Comparing homology
dimensions then gives proportionality.

As a further application of Lemma~\ref{labels}, we obtain
an approximation theorem for finite connected CW complexes
with virtually RFRS fundamental group
(Corollary~\ref{limit} in Appendix~\ref{sec:app}).
Over finite connected covers directed by factorization,
the homology dimensions, normalized by the covering degree
and the rank of the local system, converge to the
$\FF$-$L^2$-Betti numbers uniformly over all nonzero
finite-dimensional $\FF$-local systems on the covers.

\begin{remark}[Virtual fibering]
As mentioned above, in odd dimensions, Theorem~\ref{main} settles Conjecture~4.10 of Kielak, completing the first step of his program toward virtual fibering of hyperbolic
manifolds with RFRS fundamental group
\cite[\S4.2]{kielak-conj}. Indeed, for $M$ as in
Theorem~\ref{main} of odd dimension $n$, the criterion
of Fisher--Italiano--Kielak \cite[Theorem~5.3]{FIK},
applied to the set of prime fields, yields a virtual
epimorphism of $\pi_1(M)$ onto $\ZZ$ whose kernel is
of type $\mathrm{FP}_n(\FF)$ simultaneously over all
fields $\FF$.

The remaining steps concern integral Poincaré duality
and finite presentability of the kernel. The difficulty
of the latter is illustrated by a preprint of
Peng~\cite[Theorem~A and its proof]{Peng}, which constructs
a counterexample to another conjecture in Kielak's survey~\cite[Conjecture~4.6]{kielak-conj}. It is given by a closed aspherical $7$-manifold with RFRS fundamental group $G$ and vanishing $\FF$-$L^2$-Betti numbers over every field,
such that no virtual epimorphism onto $\ZZ$ has finitely
presented kernel. The manifold is not hyperbolic,
as $G$ contains $\ZZ^4$, and hence does not affect the virtual fibering program.

More generally, under the hypotheses of Theorem~\ref{ME},
for every $n\geq1$ and every field $\FF$, one group
virtually fibers with kernel of type $\mathrm{FP}_n(\FF)$
if and only if the other does, by Fisher's criterion
\cite[Theorem~B]{Fis}. This property can depend on the
characteristic of $\FF$, even for RAAGs \cite[Proposition~5.5]{FHL}. By the simultaneous
criterion above, the equivalence still holds if we
require a single virtual epimorphism to work over all
fields. The analog for
$\mathrm{FP}_n(\ZZ)$ would follow from Fisher's conjecture
\cite[Conjecture~B.1]{FisThesis}.
\end{remark}
\subsection{Structure of the paper}

In Section~\ref{sec:geom} we deduce Theorem~\ref{main} from
Theorem~\ref{ME}. Sections~\ref{sec:recognition}
and~\ref{sec:construction} develop independently the two
algebraic ingredients needed for the proof of
Theorem~\ref{ME}, which we give in
Section~\ref{sec:comparison}. Finally, in
Appendix~\ref{sec:app} we apply the results of
Section~\ref{sec:recognition} to homology growth with
local coefficients.

\subsection{Conventions}
Unless otherwise specified, we take rings to be unital, modules to be left modules and group actions to be left actions. In particular, cellular chains are left modules over the appropriate group ring. We write elements of free left modules as row
vectors, so that a matrix $A\in M_{m,n}(R)$ represents the $R$-linear map
\[
 r_A:R^m\longrightarrow R^n,\qquad x\longmapsto xA.
\]

Since the $\FF$-$L^2$-Betti numbers depend only on the
characteristic, it suffices to prove Theorem~\ref{ME}
over prime fields. We therefore assume $\FF$ countable
in Sections~\ref{sec:construction} and~\ref{sec:comparison}.

\subsection{Acknowledgments}
This work was supported by the Shanghai Institute for Mathematics and Interdisciplinary Sciences (SIMIS) under the Startup Research Fund (Grant No. 2302-SRFP-2026-0095).
The author is grateful to his postdoctoral mentor Xiaolong Hans Han for bringing Kielak's Conjecture~4.10 to his attention, and to Dawid Kielak for a brief discussion.

\subsection{AI Declaration}
The mathematical content of this paper, along with most of the writing, is due to GPT-6.3 Astra. The author directed the research and the subsequent reviews carried out by the model, and takes full responsibility for the contents of the paper.

\section{From proportionality to vanishing}\label{sec:geom}

We begin with the virtual embedding needed to apply
Theorem~\ref{ME}.

\begin{remark}\label{rmk:arith-raag}
Arithmetic lattices of simplest type have finite-index RFRS subgroups embedding in finitely generated RAAGs.
Indeed, virtual specialness follows from Haglund--Wise~\cite[Theorem~10.4]{HW} in the uniform case and Petrosyan--Sun~\cite[Theorem~7.4]{PS} in the nonuniform case; apply~\cite[proof of Proposition~4.12(iii)--(iv)]{PS} in both cases.
\end{remark}

\begin{proof}[Proof of Proposition~\ref{prop}]
Fix a torsion-free arithmetic lattice $G$ of simplest type
in $J=\operatorname{Isom}(\HH^n)$. For any lattice $\Gamma$
as in the proposition, the commuting actions
\[
 g\cdot a=ga,\qquad \gamma\cdot a=a\gamma^{-1}
\]
on $J$ with Haar measure give a measure equivalence coupling
of $G$ and $\Gamma$ \cite[\S3]{Fur}.
With Haar measure normalized to induce hyperbolic volume, the respective fundamental domains have
measures $\covol(G)$ and $\covol(\Gamma)$ by unimodularity. Moreover, both groups admit finite classifying spaces.
Using Remark~\ref{rmk:arith-raag}, Theorem~\ref{ME} therefore gives
\[
 \frac{b_j^{(2)}(\Gamma;\FF)}{\covol(\Gamma)}
 =
 \frac{b_j^{(2)}(G;\FF)}{\covol(G)}.
\]
\end{proof}

\subsection{Odd dimensions}
The case $n = 1$ corresponds to $M \simeq S^1$ and is elementary, so let $n=2m-1\ge3$. For $a\in\{2,6\}$ take torsion-free finite-index
subgroups $\Gamma_a$ of the sheet-preserving integral special
orthogonal groups of
\[
 f_a=\langle-1,\underbrace{1,\ldots,1}_{2m-2},a\rangle .
\]
These lattices are nonuniform since the forms are isotropic. Put $\epsilon=(-1)^{m-1}$ and write $\chi_D(r)=\left(\frac{D}{r}\right)$ for the Kronecker character of discriminant $D$.
The signed determinant $(-1)^m\det f_a=\epsilon a$ gives the field
$F_a=\QQ(\sqrt{\epsilon a})$ of discriminant $D_a=4\epsilon a$.
For $n\ge5$, Emery's formula \cite[Proposition~2.1(2)]{Em} gives
\[
 \covol(\Gamma_a)\in
 |D_a|^{n/2}\frac{\zeta_{F_a}(m)}{\zeta(m)}\,\Q_{>0}
 =|D_a|^{n/2}L(m,\chi_{D_a})\,\Q_{>0}.
\]
For $n=3$ the same formula follows from Humbert's covolume
$|D_a|^{3/2}\zeta_{F_a}(2)/(4\pi^2)$ for $\mathrm{PSL}_2(\mathcal O_{F_a})$
\cite[\S11]{MP}. Indeed $X\mapsto gXg^*$ preserves the integral
Hermitian lattice and $-\det X=f_a$ in coordinates
$X_{11}=x_0+x_1$, $X_{22}=x_0-x_1$, $X_{12}=x_2+\sqrt{-a}\,x_3$.
These coordinates impose only the equal-parity condition on the
diagonal entries, so their lattice has index two. Its stabilizer
in the Bianchi group has finite index and, being a lattice, also
has finite index in the integral orthogonal group.

Consequently
\begin{equation}\label{eq:covol-ratio}
 \frac{\covol(\Gamma_2)}{\covol(\Gamma_6)}
 \in 3^{-n/2}
       \frac{L(m,\chi_{8\epsilon})}{L(m,\chi_{24\epsilon})}\,\Q_{>0}.
\end{equation}

We now use the following consequence of a recent preprint of Goel~\cite{Goel}.

\begin{lemma}\label{lemma:arith-input}
    For $m\ge2$ the $L$-function values $L(m,\chi_{8\epsilon}), L(m,\chi_{24\epsilon})$
are linearly independent over $\overline{\QQ}$.
\end{lemma}
\begin{proof}
The two Kronecker
characters $\chi_{8\epsilon}, \chi_{24\epsilon}$ are distinct, primitive and of parity $\epsilon$, so the claim follows from~\cite[Theorem~1.1]{Goel}.
\end{proof}
Hence, the ratio ${\covol(\Gamma_2)}/{\covol(\Gamma_6)}$ is irrational. A nonzero
proportionality constant in Proposition~\ref{prop} would express it
as the quotient of two rational Betti numbers. It follows that $b_j^{(2)}(\Gamma;\FF)=0$ for
every lattice in Proposition~\ref{prop} in odd dimensions.

\subsection{Even dimensions}

For a closed arithmetic hyperbolic $n$-manifold $M$ of
simplest type, the upper $\FF$-Singer property (as defined in~\cite{AOS}) is equivalent to
\[
 b_j^{(2)}(M;\FF)=0\qquad\text{for all }2j>n.
\]
Indeed, by multiplicativity we may pass to a finite cover
whose fundamental group embeds in a RAAG. Such a group is
residually torsion-free nilpotent, so the equivalence follows
from \cite[\S2.6, Corollaries~4.1 and~4.4]{AOS}.

By \cite[Corollary~10.5]{AOS}, any failure of the upper
$\FF$-Singer property among closed arithmetic hyperbolic
manifolds of simplest type would give one in odd dimension.
This is impossible by the preceding subsection.

Thus $b_j^{(2)}(M;\FF)=0$ for $2j>n$, and also for $2j<n$
by Poincaré duality in a finite orientable cover.
Proposition~\ref{prop} transfers both vanishings to every
lattice under consideration. For any $M$ as in
Theorem~\ref{main}, the Euler characteristic identity
\[
 \sum_j(-1)^j b_j^{(2)}(M;\FF)=\chi(M)
\]
gives the middle value.

\section{Recognizing ranks by coset actions}\label{sec:recognition}

Recall that a Sylvester matrix rank $q$ is a nonnegative function of matrices over $R$, which satisfies $q(0)=0$, $q(1)=1$ and  $q(AB)\le\min(q(A),q(B))$,
is additive on block sums,
and bounds the rank of a block triangular matrix below by the sum
of the diagonal ranks; we allow positive rescaling. Factoring a sum
through a block sum gives subadditivity, hence
$|q(A)-q(B)|\le q(A-B)$. For orthogonal idempotents the rank of their
sum is the sum of their ranks, by factoring in both directions
through the block sum.

\begin{lemma}\label{laurent}
Every Sylvester matrix rank $q$ on a ring $R$ extends
to a Sylvester matrix rank $Q$ on the Laurent power series ring $R(\!(z)\!)$, where $z$ is a
central indeterminate.
\end{lemma}

\begin{proof}
For a matrix $B$ over $R[[z]]$, let $B_s$ be the matrix
over $R$ representing right multiplication by $B$ modulo $z^s$,
in the basis $1,z,\ldots,z^{s-1}$. Put
\begin{equation}\label{eq:laurent-rank}
 Q(B)=\lim_{s\to\infty}\frac{q(B_s)}s.
\end{equation}
The limit exists by Fekete's lemma, since $B_{s+t}$ is block
triangular with diagonal blocks $B_s,B_t$, and $q(B_s)$ is
bounded above linearly in $s$. The Sylvester axioms pass to
the limit, since truncation preserves products and block
decompositions up to permutations. Constant matrices retain
their original ranks.

Moreover, $(zB)_s$ is $B_{s-1}$ padded with a zero block row
and column. Hence $Q(zB)=Q(B)$, so clearing negative powers
of $z$ gives a well-defined Sylvester rank on $R(\!(z)\!)$.
\end{proof}

\begin{remark}
The same truncations appear in Jaikin-Zapirain's
construction of the \emph{natural transcendental extension}
of a Sylvester rank~\cite[\S7.2]{JZext} and its generalization by Jiang
and Li~\cite[\S9.2]{JL}.
\end{remark}

\begin{lemma}\label{labels}
Let $G$ be an infinite finitely generated RFRS group,
$A\in M_{m,n}(\FF G)$ and $\eta>0$. There exists a finite
transitive $G$-set $P$ with the following property.

Let $R$ be a unital $\FF$-algebra equipped with a Sylvester
matrix rank $q$, let $e\in R$ be an idempotent, and let
$u:G\to(eRe)^\times$ be a representation. We extend $u$ $\FF$-linearly to $\FF G$ and apply it entrywise to matrices.
Suppose that there are pairwise orthogonal idempotents
$e_a\in eRe$, indexed by $a\in P$, satisfying
\[
 \sum_{a\in P}e_a=e,\qquad
 u_g e_a u_g^{-1}=e_{ga}.
\]
Then
\[
 \big|q(u(A))-q(e)\rk_{D_G}A\big|\leq\eta q(e).
\]
\end{lemma}

\begin{proof}
Put $r=\rk_{D_G}A$. Apply \cite[Theorem~7.1]{OS} to the
two-term complex defined by $A$. By the last paragraph of
its proof, there exist a finite-index subgroup $U\leq G$
and a primitive character $\phi:U\twoheadrightarrow\Z$ such
that the restriction-of-scalars matrix $A[U]$ is equivalent
over the Novikov ring $\mathcal N=\widehat{\FF U}^{\phi}$ to a
rectangular diagonal matrix with $dr$ ones and all remaining
entries zero, where $d=[G:U]$. Here $\mathcal N$ consists of formal sums over $U$ with coefficients in $\FF$ and finite support below every $\phi$-height bound.

For representatives $s_1,\ldots,s_d$ of $G/U$, use the left
$\FF U$-basis $(s_i^{-1})_i$ of $\FF G$. Then $A[U]$ is obtained
by replacing each $g\in G$ by the matrix
\[
 g[U]_{ij}=
 \begin{cases}
 s_i^{-1}gs_j & \text{if }gs_jU=s_iU,\\
 0 & \text{otherwise}.
 \end{cases}
\]

Choose an integer $L\geq0$ bounding the absolute $\phi$-heights of all
group elements occurring in $A[U]$. Choose $N>2L$ such that
$2Ln/N<\eta$, and put
\[
 K=\ker(\phi\bmod N),\qquad P=G/K.
\]

Suppose $u$ and $(e_a)_{a\in P}$ are as in the statement. If $q(e)=0$, then $q(u(A))=0$ since
$u(A)=(eI_m)u(A)$. Hence we may assume $q(e)>0$.
Put
\[
 f=\sum_{a\in U/K}e_a.
\]
The idempotents $u_{s_i}fu_{s_i}^{-1}$ correspond to the
fibers of $G/K\to G/U$. They are therefore orthogonal
and sum to $e$. In particular,
\[
 q(f)=q(e)/d.
\]

Since $U$ preserves $U/K$, the idempotent $f$ commutes
with every $u_h$, $h\in U$. Hence we have a representation
\[
 v:U\longrightarrow(fRf)^\times,\qquad h\longmapsto u_hf.
\]

We claim that
\[
 q(u(A))=q(v(A[U])).
\]
Indeed, consider the mutually inverse left $R$-module
isomorphisms
\[
 Re
 \underset{r_Y}{\overset{r_X}{\rightleftarrows}}
 (Rf)^d,\qquad
 X=(u_{s_i}f)_i,\quad Y=(fu_{s_i}^{-1})_i,
\]
where $X$ is a row and $Y$ a column. We have $XY=e$
and $YX=fI_d$. Moreover,
\[
 (Yu_gX)_{ij}
 =fu_{s_i^{-1}gs_j}f
 =
 \begin{cases}
 v(s_i^{-1}gs_j)&\text{if }gs_jU=s_iU,\\
 0&\text{otherwise}.
 \end{cases}
\]
Thus $Yu_gX=v(g[U])$. Applying these changes of coordinates
to each source and target summand of $u(A)$ gives
$v(A[U])$. Since the changes are reversible, they preserve
rank, proving the claim.

By Lemma~\ref{laurent}, the restriction of $q$ to $fRf$
extends to a Sylvester rank $Q$ on $S \coloneqq (fRf)(\!(z)\!)$.
The assignment
\[
 h\longmapsto z^{\phi(h)}v(h)
\]
extends to a homomorphism $v_z:\mathcal N\to S$.

Put $B(z)=v_z(A[U])$. The diagonal form of $A[U]$ over
$\mathcal N$ gives
\[
 Q(B(z))=dr\,q(f)=r\,q(e).
\]

Identify $U/K$ with $\Z/N$ via $\phi$, and denote the
corresponding idempotents by $f_0,\ldots,f_{N-1}$. Thus
\[
 f=\sum_{i=0}^{N-1}f_i,\qquad
 q(f_i)=\frac{q(f)}N,\qquad
 v(h)f_iv(h)^{-1}=f_{i+\phi(h)\bmod N}.
\]

Put
\[
 T=\sum_{i=0}^{N-1}z^if_i,\qquad
 T^{-1}=\sum_{i=0}^{N-1}z^{-i}f_i.
\]
Whenever $0\leq i+\phi(h)<N$, we have
\[
 T^{-1}z^{\phi(h)}v(h)Tf_i=v(h)f_i.
\]

Put $D=(T^{-1}I_{dm})B(z)(TI_{dn})-B(1)$, where $B(1)=v(A[U])$.
Then $D(f_i I_{dn})=0$ for $L\leq i<N-L$. Thus $D=DE$ for the
projection on the target
\begin{equation}
 E=\left(\sum_{i=0}^{L-1}f_i+\sum_{i=N-L}^{N-1}f_i\right)I_{dn}.
\end{equation}
Hence
\begin{equation}\label{eq:rank-estimate}
 \begin{aligned}
 \big|q(u(A))-r q(e)\big|
 &=\big|Q(B(1))-Q(B(z))\big|\\
 &\leq Q(D)\leq Q(E)=\frac{2Ldn}{N}q(f)=\frac{2Ln}{N}q(e)
 \leq\eta q(e).
 \end{aligned}
\end{equation}
\end{proof}

This lemma can be used to prove an approximation result for $\FF$-$L^2$-Betti numbers along finite covers: see Appendix~\ref{sec:app}.

\section{A regular algebra for a measure-preserving action}\label{sec:construction}

Throughout this section and the next, countable sets
are equipped with the discrete $\sigma$-algebra.
A ring is \emph{von Neumann regular},
or simply \emph{regular}, if every element $a$ has an inner inverse,
that is, an element $b$ with $aba=a$.

\begin{lemma}\label{action}
Suppose that $G$ embeds in a finitely generated RAAG and
acts by measure-preserving transformations on a probability
space $(Y,\nu)$. Write $\FF(Y)$ for the algebra of measurable $\FF$-valued
functions modulo equality almost everywhere, with $g\cdot f=f\circ g^{-1}$.
The algebraic crossed product admits a unital homomorphism
$\pi:\FF(Y)\rtimes G\to R$ to a regular $\FF$-algebra with a
Sylvester matrix rank $q$ such that $q(\pi(1_E))=\nu(E)$ for
every measurable $E\subseteq Y$.
\end{lemma}

\subsection{Reduction to free groups}

All algebra automorphisms below are $\FF$-linear. We shall adjoin
one free group at a time, retaining the action of the remaining
generators.

\begin{lemma}\label{free}
Let the free group $F(S)$ on $S$ act on a regular
$\FF$-algebra $R$ by automorphisms preserving a
normalized Sylvester rank $q$.
Let $B$ be a group, also acting on $R$
by rank-preserving automorphisms, and acting on $S$ by permutations,
with $b\alpha_s b^{-1}=\alpha_{b\cdot s}$, where $\alpha_s$ is
the action of $s\in S$ on $R$. Then there is a $B$-equivariant
unital homomorphism
\[
 R\rtimes F(S)\longrightarrow R'
\]
to a regular $\FF$-algebra with a $B$-invariant Sylvester rank
whose pullback to $R$ is $q$.
\end{lemma}

\begin{proof}[Proof of Lemma~\ref{action} assuming Lemma~\ref{free}]
First suppose a finitely generated RAAG $A$ acts on $(R,q)$
as above. We construct a unital homomorphism from $R\rtimes A$
to a regular algebra whose rank pulls back to $q$ on $R$.
We induct on the number of vertices, starting with the empty
graph. Delete a vertex $v$, let $B$ be the remaining RAAG and
let $C\le B$ be generated by the neighbors of $v$. Then
\[
 A=F(B/C)\rtimes B,
\]
where $B$ acts by left translation. The generator at $bC$ maps to
$bvb^{-1}$. The inverse fixes $B$ and sends $v$ to the generator
at $C$, by the defining relations. Equivariance in Lemma~\ref{free}
gives a map
\[
 R\rtimes A=(R\rtimes F(B/C))\rtimes B\longrightarrow R'\rtimes B,
\]
so induction applies to the action of $B$ on $R'$.

For $G\le A$, coinduce the given action on $Y$ to the space
of functions $u:A\to Y$ satisfying $u(ag)=g^{-1}u(a)$, with
$(a\cdot u)(t)=u(a^{-1}t)$ and product measure in the coordinates
given by representatives of $A/G$. Evaluation at $1$ is measure
preserving and $G$-equivariant. On this space the algebra of
measurable $\FF$-valued functions modulo null sets is regular
by pointwise inversion off the zero set. Integrating pointwise
matrix rank gives an $A$-invariant Sylvester rank. Finally, apply the
preceding construction, pulling back functions on $Y$ along
evaluation at $1$.
\end{proof}

\subsection{Dimension and ultraproducts}

On a regular ring $R$, a normalized Sylvester rank $q$ determines
a unique length function $\dim_R$ on all left $R$-modules with
\[
 \dim_R(R^m A)=q(A)\qquad(A\in M_{m,n}(R))
\]
by \cite[Theorem~2.4, Corollary~4.3 and the paragraph following it]{Li}.
For maps between finitely generated projectives, extending by zero
on complements gives the same formula. By additivity on short
exact sequences, the dimension of homology is the dimension of
the chain module minus the ranks of the two adjacent differentials.
This remains true after rescaling. Matrix rings over $R$ and
their corners are regular, since finitely generated submodules of
projectives split off \cite[Proposition~3.1(2)]{JZext}.

Fix a nonprincipal ultrafilter $\omega$ on $\mathbb N$. For
algebras $R_d$ with Sylvester ranks $q_d$ whose unit ranks are
bounded above and away from zero, form the metric ultraproduct
\[
 \prod_\omega(R_d,q_d)=
 \prod_d R_d\big/\{(a_d):\lim_\omega q_d(a_d)=0\}.
\]
Matrix ranks are given by ultralimits, which are well defined
since the rank of a matrix is at most the sum of the ranks
of its entries. Regularity of the factors implies regularity
of the ultraproduct by taking inner inverses coordinatewise
\cite[\S5.7]{JZext}.

\subsection{Adjoining a free group}

We now proceed to prove Lemma~\ref{free}. Our construction is closely related to Schofield's method of
adjoining free indeterminates and universally localizing at full maps~\cite[Theorems~6.1--6.3]{Sch}. We circumvent the
$\aleph_0$-hereditary hypothesis in his Theorem~6.3 by using approximate inner inverses and a metric ultraproduct.

\begin{proof}[Proof of Lemma~\ref{free}]
We construct an algebra $D$ over which every square matrix admits
an inner inverse up to an error of rank less than one. In $M_d(D)$
with normalized rank this error has rank less than $1/d$, so it
vanishes in the metric ultraproduct.

Form the tensor algebra $T=T_R(M)$ of the $R$-bimodule
\[
 M=\bigoplus_{s\in S}x_s R\ \oplus\
   \bigoplus_{i\ge1}(R\otimes_\FF R)y_i,\qquad
 x_s a=\alpha_s(a)x_s .
\]
Here $y_i$ simply denotes $1\otimes 1$ in the $i$th copy
of $R\otimes_\FF R$; we will use the $y_i$ to enlarge matrices. In the following, we shall write $\dim=\dim_R$ for brevity.

\paragraph{The rank on $T$.}
For $A\in M_{m,n}(T)$ put
\begin{equation}\label{cost}
 \rho(A)=\inf_{T^m A\subseteq N\subseteq T^n}\dim(N/MN),
\end{equation}
where $N$ runs over left $T$-submodules. Multiplication identifies
$M\otimes_R N$ with $MN$, since $M$ is free as a right $R$-module
and $M\otimes_R T^n$ identifies with the positive-degree part of $T^n$.

We have $\rho(0)=0$ and $\rho(I_n)=n$. Left multiplication of $A$
can only shrink its image, and right multiplication by $C$ induces
a surjection $N/MN\to NC/M(NC)$. This gives the product inequality.

For a lower block triangular matrix let $N_1$ be the intersection
of $N$ with the first target summand and $N_2$ its projection to
the second. They contain the respective diagonal images. Tensoring
$0\to N_1\to N\to N_2\to0$ with $M$ and using the identification
above gives
\[
 0\longrightarrow N_1/MN_1\longrightarrow N/MN
 \longrightarrow N_2/MN_2\longrightarrow0 .
\]
Additivity gives the block triangular axiom, and for block sums the
reverse inequality follows by taking direct sums of submodules.
Thus $\rho$ is a Sylvester matrix rank.

\paragraph{Linear matrices.}
Call $A$ \emph{linear} if its entries lie in $R\oplus M$. In this case
\begin{equation}\label{pencil}
 \rho(A)=\inf_{UA\subseteq V+MV}(m-\dim U+\dim V),
\end{equation}
where $U\subseteq R^m$ and $V\subseteq R^n$ are left $R$-submodules.
Indeed, for $N$ in \eqref{cost} put
\[
 V=N\cap R^n,\qquad U=\{u\in R^m:uA\in V+MN\}.
\]
Expanding in a right $R$-basis of $M$ gives $MN\cap M^n=MV$,
so $UA\subseteq V+MV$. Now $V$ embeds in $N/MN$ and $u\mapsto uA$
induces an injection $R^m/U\to N/(V+MN)$. Hence
$\dim(N/MN)\ge m-\dim U+\dim V$.

Conversely, given $U,V$ in \eqref{pencil}, take $N=TV+T^m A$.
Since $MN=T_+N$, where $T_+$ is the ideal of positive-degree
elements, the quotient $N/(V+MN)$ is generated over $R$ by
the rows of $A$. Thus $u\mapsto uA$ induces a surjection
$R^m/U\to N/(V+MN)$. Since $V\cap MN=0$, this proves the
reverse inequality.

For $A$ over $R$ the expression in \eqref{pencil} is at least
$\dim(R^m A)$, with equality for $U=R^m$ and $V=R^m A$.
Thus $\rho$ extends $q$. Also $\rho(x_s)=1$, since
$Ux_s\subseteq V+MV$ implies $\alpha_s^{-1}(U)\subseteq V$
and $\alpha_s$ preserves dimension by uniqueness.

\paragraph{Approximate inner inverses.}
Let $D$ be the universal localization of $T$ at the square matrices
of full $\rho$-rank. Since localization is a ring epimorphism,
\cite[Theorems~8.1 and~8.4]{Li} give a unique extension of $\rho$
to $D$. We claim that
\begin{equation}\label{approx-inverse}
 \text{for every } A\in M_n(D) \text{ there exists } C\in M_n(D)
 \text{ with } \rho(ACA-A)<1 .
\end{equation}

First, we assume that $A$ is linear. Put $h=n-\lfloor\rho(A)\rfloor$.
If $h=0$, take $C=A^{-1}$; otherwise enlarge $A$ to
\[
 H=\begin{pmatrix}A&Y\\ Z&W\end{pmatrix}\in M_{n+h}(T),
\]
using distinct $y_i$ absent from $A$ for all new entries.
We show that $H$ has full rank. By \eqref{pencil} it suffices
to prove $\dim U\le\dim V$ whenever $UH\subseteq V+MV$ for
$R$-submodules $U,V\subseteq R^{n+h}$.

If $u\in U$ has $u_i\ne0$ and $H_{ij}$ is a new entry, then
the standard row $e_j$ belongs to $V$. Indeed, the component
of $uH$ at this letter gives $u_i\otimes e_j\in R\otimes_\FF V$, and then we can apply an $\FF$-linear functional on the first factor taking
$u_i$ to $1$.

Thus, if $U$ projects nontrivially onto the last $h$ coordinates,
then $V=R^{n+h}$; otherwise, we may assume $0\ne U\subseteq R^n$
in the first summand. The same argument gives $V=V_0\oplus R^h$
for some $V_0\subseteq R^n$. Projecting onto the first summand
gives $UA\subseteq V_0+MV_0$, so \eqref{pencil} yields
\[
 \dim U-\dim V_0\le n-\rho(A)\le h .
\]
This proves the claim about $H$.

Write $H^{-1}=\left(\begin{smallmatrix}C&P\\Q&J\end{smallmatrix}\right)$
over $D$. Since $AC+YQ=I_n$ and $QA+JZ=0$, we have
$ACA-A=YJZ$. Moreover,
\[
 \begin{pmatrix}A&Y\\0&I_h\end{pmatrix}H^{-1}
 =\begin{pmatrix}I_n&0\\Q&J\end{pmatrix}.
\]
Eliminating $Y$ and $Q$ on the respective sides gives
$\rho(A)+h=n+\rho(J)$. Hence
\begin{equation}\label{eq:fractional-error}
 \rho(ACA-A)\le\rho(J)=\rho(A)-\lfloor\rho(A)\rfloor<1.
\end{equation}

We now reduce the general case to the linear one. We use the
same notation for matrices over $T$ and their images over $D$.
We claim that for every $A\in M_n(D)$ there exist a linear
matrix $L\in M_{n+s}(T)$ and invertible matrices $U,V$ over $D$
such that
\[
 L=U\diag(A,I_s)V.
\]

Indeed, applying~\cite[Theorem~8.3]{Li} entrywise and combining
denominators by block sums, we can write $A=PH^{-1}Q$ with
$P,H,Q$ over $T$ and $H$ invertible over $D$.
Block elimination gives
\[
 \begin{pmatrix}A_0&P\\-Q&H\end{pmatrix}
 \sim_D\diag(A_0+PH^{-1}Q,H).
\]
Taking $A_0=0$ reduces the claim to matrices over $T$.
Taking $H=1$, with $P$ a column supported at $i$ and $Q$ a row
supported at $j$, splits a product in entry $(i,j)$ into its
two factors. Repeatedly splitting off one letter from a monomial
of degree at least two gives the required linear matrix.

Put $B=\diag(A,I_s)$ and choose $C$ with $\rho(LCL-L)<1$.
Then
\[
 B(VCU)B-B=U^{-1}(LCL-L)V^{-1}.
\]
Writing $C_0$ for the upper-left $n\times n$ block of $VCU$,
we obtain by taking the corresponding block
\[
 \rho(AC_0A-A)\le\rho(LCL-L)<1.
\]
This proves \eqref{approx-inverse}.

\paragraph{Passage to a regular algebra.}
Take $R'=\prod_\omega(M_d(D),\rho/d)$. Applying
\eqref{approx-inverse} to each $A_d\in M_d(D)$ gives $C_d$
with $\rho(A_d C_d A_d-A_d)/d<1/d$. Thus $[(C_d)]$ is an
inner inverse of $[(A_d)]$. The map $D\to R'$, $a\mapsto[(aI_d)]$,
preserves matrix ranks, since each matrix becomes a block sum of
$d$ copies up to permutations. Each $x_s$ is a unit in $D$.
Sending $s$ to the image of $x_s$ gives the required homomorphism.

The action of $B$ extends to $T$ by permuting the $x_s$ and
fixing the $y_i$. It preserves \eqref{cost} by uniqueness of the
length function, hence extends to $D$ preserving the unique
extended rank and acts coordinatewise on $R'$.
\end{proof}

\section{Proportionality under measure equivalence}
\label{sec:comparison}

We now prove Theorem~\ref{ME}.
Our argument is inspired by Gaboriau's proportionality
principle for classical $L^2$-Betti numbers~\cite[Theorem~6.3]{Gab} and Sauer's algebraic treatment
of measured groupoids \cite[Sections~4--5]{Sauer}.
Related constructions include the comparison of projective
resolutions in \cite{SauerQI,LSW}, the fiberwise contractions
in \cite{NR} and the use of rank completion in \cite{ST}.

Let $(\Omega,\mu)$ be a measure equivalence coupling as in
Theorem~\ref{ME}, with fundamental domains $X$ for $G$ and
$Y$ for $L$. All constructions are understood modulo null sets.
If either group is finite, so is the other, and both are
trivial since they admit finite classifying spaces.
We may therefore assume that both groups are infinite.

Passing to a subgroup of finite index $d$ multiplies both
the $\FF$-$L^2$-Betti numbers and the measure of the
corresponding fundamental domain by $d$, since the new
domain can be taken to be a union of $d$ translates of
the original one. Thus, interchanging the groups if necessary,
we may assume that $G,L$ are RFRS and that $G$ embeds in
a finitely generated RAAG. Only $G$ needs the embedding.

To apply Lemma~\ref{labels}, we augment the coupling by
the profinite completions of both groups.
Replace $\Omega$ by $\Omega\times\widehat G\times\widehat L$
with the product of $\mu$ and the two Haar probability measures,
and take the commuting left actions
\[
 g(s,x,y)=(gs,gx,y),\qquad
 \ell(s,x,y)=(\ell s,x,\ell y).
\]
Taking the products of $X,Y$ with both profinite factors
gives fundamental domains of unchanged measure.
We retain the notation $\Omega,\mu,X,Y$.

The induced action of $G$ on $Y$ sends $y$ to the unique
$L$-translate $g\cdot y$ of $gy$ in $Y$, and similarly for
$L$ on $X$. These actions preserve measure by countable
subdivision.

\subsection{The common algebra}

Give $Z=Y\sqcup X$ the sum measure and let $\pi:Z\to\Omega$
be the map given by inclusion on each component.
An \emph{arrow} $\alpha:w\to z$ is a quadruple
$(w,z,g,\ell)\in Z^2\times G\times L$ satisfying
$\pi(z)=g\ell\pi(w)$. We call $(g,\ell)$ its label.
Composition is given by
\[
 (z,v,h,k)\circ(w,z,g,\ell)=(w,v,hg,k\ell).
\]
In groupoid terminology, this is the pullback along $\pi$
of the transformation groupoid $(G\times L)\ltimes\Omega$.

An element $a$ of $\mathcal A$ assigns to each $z\in Z$
a finite formal sum
\[
 \sum_{\alpha:w\to z}a_\alpha\alpha,\qquad a_\alpha\in\FF,
\]
modulo equality almost everywhere. For each fixed label
and source component $C\in\{Y,X\}$, the corresponding
coefficient must be measurable in $z$, understood to be
zero whenever no such arrow exists.

Multiplication in $\mathcal A$ and its left action on the
space $L^0(Z,\FF)$ of measurable functions modulo null sets
are given by
\[
 (ab)_\gamma=\sum_{\alpha\circ\beta=\gamma}a_\alpha b_\beta,
 \qquad (af)(z)=\sum_{\alpha:w\to z}a_\alpha f(w).
\]
For each fixed label and choice of source and target
components, the map from targets to sources is a restriction
of a measure-preserving transformation of $\Omega$.
Since there are only countably many such maps, the formulas
are well defined modulo null sets. At each target only
finitely many composable pairs, or triples, contribute,
giving closure under multiplication and associativity.

The identity arrows on a measurable $E\subseteq Z$
give a diagonal idempotent $e_E$. Thus, for $a\in\mathcal A$, $e_Ea$ restricts targets to $E$ and $ae_E$ restricts sources to $E$.

For $g\in G$ let $u_g$ be the characteristic function of
the arrows with both endpoints in $Y$ and first label $g$.
Similarly, for $\ell\in L$ let $v_\ell$ be the characteristic
function of the arrows with both endpoints in $X$ and
second label $\ell$. Each $y\in Y$ is the source of exactly
one arrow in the support of $u_g$, with target $g\cdot y$,
and similarly for $v_\ell$. Hence
\[
 u_gu_h=u_{gh},\qquad v_\ell v_k=v_{\ell k},
 \qquad u_1=e_Y,\quad v_1=e_X.
\]
Extending linearly gives unital homomorphisms
\[
 \FF G\longrightarrow e_Y\mathcal A e_Y,\qquad
 \FF L\longrightarrow e_X\mathcal A e_X.
\]

\subsection{The two resolutions}

Let $C_*^G,C_*^L$ be the finite free cellular resolutions
of $\FF$ over $\FF G,\FF L$, respectively. We claim that
\begin{equation}\label{eq:proj-res}
 \mathcal A e_Y\otimes_{\FF G}C_*^G,\qquad
 \mathcal A e_X\otimes_{\FF L}C_*^L
\end{equation}
are projective resolutions of the same left $\mathcal A$-module
$L^0(Z,\FF)$. Their terms are finite sums of the projective
left ideals $\mathcal A e_Y$ and $\mathcal A e_X$, respectively.

Indeed, $\mathcal A e_Y$ consists of those functions in
$\mathcal A$ supported on arrows with source in $Y$.
For each target $z$ and $g\in G$ there is exactly one such
arrow $\alpha(z,g)$ with first label $g$, since the condition
$\ell^{-1}g^{-1}\pi(z)\in Y$ determines $\ell$ uniquely.
Thus we have an isomorphism of right $\FF G$-modules
\[
 \mathcal A e_Y\longrightarrow L^0(Z,\FF G),\qquad
 a\longmapsto F_a,\qquad
 F_a(z)=\sum_{g\in G}a_{\alpha(z,g)}g.
\]
Indeed, right multiplication by $u_h$ replaces the first
label $g$ by $gh$, so $F_{au_h}(z)=F_a(z)h$.

Since each $C_k^G$ is finite free, the maps
\[
 \mathcal A e_Y\otimes_{\FF G}C_k^G
 \longrightarrow L^0(Z,C_k^G),\qquad
 a\otimes c\longmapsto[z\mapsto F_a(z)c],
\]
are isomorphisms of $\FF$-vector spaces under which the
differentials act pointwise. The augmentation $\varepsilon:C_0^G\to\FF$ applied
pointwise corresponds to the $\mathcal A$-linear map
\[
 a\otimes c\longmapsto\varepsilon(c)\,a1_Y,
\]
which is balanced since $u_g1_Y=1_Y$ for every $g\in G$.

An $\FF$-linear contracting homotopy of the augmented
complex $C_*^G$ applies pointwise, since its terms are
countable and discrete, proving exactness.
The same argument applies to $X$ and $L$. Thus both
complexes are projective resolutions of $L^0(Z,\FF)$
and hence are chain homotopy equivalent over $\mathcal A$.

\subsection{Constructing the rank}

We construct a unital homomorphism $\Phi:\mathcal A\to R'$
to a regular algebra with Sylvester rank $q'$ satisfying
\begin{equation}\label{measure}
 q'(\Phi(e_E))=\mu(E)/\mu(Y)
\end{equation}
for every measurable $E\subseteq Z$.

Apply Lemma~\ref{action} to the induced action of $G$ on
$Y$ with normalized measure, obtaining a regular algebra $R$
with Sylvester rank $q$ and a homomorphism
\[
 \varphi:\FF(Y)\rtimes G\longrightarrow R,\qquad
 q(\varphi(1_E))=\mu(E)/\mu(Y).
\]

Enumerate $L=\{\ell_1,\ell_2,\ldots\}$. Since $Y$ is a
fundamental domain for $L$, the sets
\[
 Z_i=\{w\in X:\ell_i\pi(w)\in Y\},\qquad i\ge1,
\]
form a measurable partition of $X$. Put $Z_0=Y$ and
$\ell_0=1$. The measure-preserving bijections
\[
 \theta_i:Z_i\longrightarrow
 Y_i\coloneqq\ell_i\pi(Z_i)\subseteq Y,\qquad
 w\longmapsto\ell_i\pi(w),
\]
identify $Z$ with the disjoint union of indexed copies
of the $Y_i$.

An arrow $\alpha:w\to z$ with $w\in Z_i$, $z\in Z_j$
and label $(g,\ell)$ gives an arrow
\[
 \theta_i(w)\longrightarrow\theta_j(z)
 \qquad\text{with label }(g,\ell_j\ell\ell_i^{-1}),
\]
by composition with the arrows implementing $\theta_i^{-1}$
and $\theta_j$ at the source and target, respectively.

Conversely, given $i,j,g$ and $y\in Y_j$, put
$y'=g^{-1}\cdot y$ using the induced action.
If $y'\in Y_i$, let $\lambda\in L$ be the unique element
with $\lambda gy'=y$. The original arrow is then
\[
 \alpha=\bigl(\theta_i^{-1}(y'),\theta_j^{-1}(y),
              g,\ell_j^{-1}\lambda\ell_i\bigr).
\]
For $a\in\mathcal A$ define $a_{ji,g}(y)=a_\alpha$ in this
case and zero otherwise, obtaining a measurable function
on $Y$.

In these coordinates the convolution formula becomes
\begin{equation}\label{eq:convolution}
 (ab)_{ki,t}(y)
 =\sum_{j\ge0}\sum_{hg=t}
   a_{kj,h}(y)\,b_{ji,g}(h^{-1}\cdot y).
\end{equation}
Indeed, a decomposition into arrows with first labels $g$
and $h$, passing through copy $j$, has intermediate point
$\theta_j^{-1}(h^{-1}\cdot y)$. These data uniquely
determine both arrows whenever the corresponding coefficients
are nonzero. By the crossed-product identity
\[
 (a_{kj,h}h)(b_{ji,g}g)
 =a_{kj,h}(b_{ji,g}\circ h^{-1})\,hg,
\]
this agrees with matrix multiplication over $\FF(Y)\rtimes G$
whenever only finitely many entries and group labels occur.

Exhaust $G$ by increasing finite sets $F_N$ containing $1$.
For $a\in\mathcal A$ put
\[
 \widetilde a_N=
 \left(\sum_{g\in F_N}a_{ji,g}g\right)_{j,i=0}^N
 \in M_{N+1}(\FF(Y)\rtimes G),
 \qquad a_N=\varphi(\widetilde a_N),
\]
where $\varphi$ is applied entrywise.
Since $a_{ji,g}(y)$ vanishes unless $y\in Y_j$ and
$g^{-1}\cdot y\in Y_i$, we have
\[
 1_{Y_j}(a_{ji,g}g)1_{Y_i}=a_{ji,g}g.
\]
Consequently, putting
\[
 p_N=\diag\bigl(\varphi(1_{Y_0}),\ldots,\varphi(1_{Y_N})\bigr),
\]
we have $a_N=p_Na_Np_N$, so
\[
 a_N\in R_N\coloneqq p_N M_{N+1}(R)p_N.
\]
The unnormalized matrix rank induced by $q$ restricts
to a Sylvester rank $q_N$ on $R_N$ with
\[
 1\le q_N(p_N)
 =\sum_{i=0}^N\frac{\mu(Y_i)}{\mu(Y)}
 \le 1+\frac{\mu(X)}{\mu(Y)}.
\]
Take the metric ultraproduct $(R',q')$ of the regular
rings $(R_N,q_N)$ as in Section~\ref{sec:construction}.

The map $\Phi:a\mapsto[(a_N)]$ is additive and unital,
since $(e_Z)_N=p_N$. To check multiplicativity, write
\[
 C_N=\widetilde{(ab)}_N-\widetilde a_N\widetilde b_N,
 \qquad (C_N)_{ji}=\sum_{g\in G}c^{(N)}_{ji,g}g.
\]
For $0\le j\le N$ put
\[
 E_{j,N}=\{y\in Y_j:c^{(N)}_{ji,g}(y)\ne0
                   \text{ for some }i,g\}.
\]
Then
\[
 C_N=\diag(1_{E_{0,N}},\ldots,1_{E_{N,N}})C_N.
\]
Applying $\varphi$ entrywise and using the product inequality
and block additivity gives
\begin{equation}\label{eq:mult-error}
 q_N\bigl((ab)_N-a_Nb_N\bigr)
 \le\sum_{j=0}^N\frac{\mu(E_{j,N})}{\mu(Y)}
 =\frac{\mu(E_N)}{\mu(Y)},
 \qquad E_N=\bigsqcup_{j=0}^N\theta_j^{-1}(E_{j,N}).
\end{equation}

At almost every target $z\in Z$, only finitely many arrows
in the support of $a$ end at $z$, and only finitely many
arrows in the support of $b$ end at their sources.
For sufficiently large $N$, the truncation retains all
these arrows and their composites, including their first
labels and the indices of their endpoints. Thus the two
convolution calculations agree at $z$, so $1_{E_N}\to0$
almost everywhere. Since $\mu(Z)<\infty$, dominated
convergence gives $\mu(E_N)\to0$, proving multiplicativity.

Finally, for a measurable $E\subseteq Z$ put
$E^{(i)}=\theta_i(E\cap Z_i)$. Since $e_E$ is supported
on identity arrows and $1\in F_N$, we have
\[
 (e_E)_N=\diag\bigl(\varphi(1_{E^{(0)}}),\ldots,
                     \varphi(1_{E^{(N)}})\bigr).
\]
Hence
\[
 q'(\Phi(e_E))
 =\lim_\omega q_N((e_E)_N)
 =\lim_\omega\sum_{i=0}^N\frac{\mu(E\cap Z_i)}{\mu(Y)}
 =\frac{\mu(E)}{\mu(Y)},
\]
as required.

\subsection{Proportionality}

Apply $R'\otimes_{\mathcal A}-$ to the chain homotopy
equivalence constructed above. We obtain chain homotopy
equivalent complexes of finitely generated projective
$R'$-modules
\[
 R'e_Y\otimes_{\FF G}C_*^G,\qquad
 R'e_X\otimes_{\FF L}C_*^L,
\]
where we use the same notation for elements of $\mathcal A$
and their images under $\Phi$.

We verify the hypotheses of Lemma~\ref{labels} for the
representation $g\mapsto u_g$ in $(e_YR'e_Y)^\times$.
Let $P$ be any finite transitive $G$-set and fix $a_0\in P$.
The action of $G$ on $P$ factors through a finite quotient
$Q$ of $G$. Writing $\rho:\widehat G\to Q$ for the
corresponding coordinate projection, we obtain a
measurable map
\[
 \sigma:Y\longrightarrow P,\qquad
 (s,x,y)\longmapsto \rho(x)a_0.
\]
This map is $G$-equivariant, since the $L$-translate
defining the induced action leaves the $\widehat G$-coordinate
unchanged.

The fibers $E_a=\sigma^{-1}(a)$ partition $Y$, so the
diagonal idempotents $e_{E_a}$ are pairwise orthogonal
and sum to $e_Y$. Moreover, for every measurable $E\subseteq Y$
we have
\[
 u_g e_E=e_{g\cdot E}u_g,
\]
since restricting the sources of the arrows defining $u_g$
to $E$ is equivalent to restricting their targets to
$g\cdot E$. Hence
\[
 u_g e_{E_a}u_{g^{-1}}=e_{g\cdot E_a}=e_{E_{ga}}.
\]
These identities hold in $\mathcal A$ and therefore in $R'$.
The same argument using the $\widehat L$-coordinate applies
to $\ell\mapsto v_\ell$ in $(e_XR'e_X)^\times$.

If $A\in M_{m,n}(\FF G)$ is a differential matrix of $C_*^G$,
the corresponding differential after extension of scalars
is right multiplication by $u(A)$ between finite direct sums
of $R'e_Y$. Since $(e_YI_m)u(A)=u(A)$, we have
\[
 (R'e_Y)^m u(A)=(R')^m u(A),
\]
so the dimension of its image is $q'(u(A))$.
As the required idempotents exist for every finite transitive
$G$-set, Lemma~\ref{labels} gives
\[
 q'(u(A))=q'(e_Y)\rk_{D_G}A
\]
by letting $\eta\to0$. Similarly, for every differential
matrix $B$ of $C_*^L$,
\[
 q'(v(B))=q'(e_X)\rk_{D_L}B.
\]

Since $\dim_{R'}R'e_Y=q'(e_Y)$ and similarly for $e_X$,
the formula for homology dimensions in
Section~\ref{sec:construction} gives
\[
 \dim_{R'}H_j(R'e_Y\otimes_{\FF G}C_*^G)
 =q'(e_Y)b_j^{(2)}(G;\FF),
\]
and analogously for $L$. Equating these dimensions by
chain homotopy equivalence and using \eqref{measure}, we obtain
\[
 b_j^{(2)}(G;\FF)
 =q'(e_Y)b_j^{(2)}(G;\FF)
 =q'(e_X)b_j^{(2)}(L;\FF)
 =\frac{\mu(X)}{\mu(Y)}\,b_j^{(2)}(L;\FF).
\]
This proves Theorem~\ref{ME}, and hence Theorem~\ref{main}.

\appendix
\makeatletter
\let\savedseccntformat\@seccntformat
\renewcommand*{\@seccntformat}[1]{\appendixname~\thesection.\enspace}
\section{Homology growth with local coefficients}\label{sec:app}
\let\@seccntformat\savedseccntformat
\makeatother

We prove a general approximation result as a consequence of Lemma~\ref{labels}.

\begin{cor}\label{limit}
Let $X$ be a finite connected CW complex with virtually
RFRS fundamental group $\Gamma$, and let $\FF$ be any field. For a finite-index subgroup $H\le_f\Gamma$ put
$X_H=H\backslash\widetilde X$, and for a right $\FF H$-module
$W$ write
\[
 H_j(X_H;W)=
 H_j(W\otimes_{\FF H}C_*(\widetilde X;\FF)).
\]
Then for every $j\ge0$,
\[
 \lim_{H\le_f\Gamma}\;\sup_W
 \left|
 \frac{\dim_\FF H_j(X_H;W)}{[\Gamma:H]\dim_\FF W}
 -b_j^{(2)}(X;\FF)
 \right|=0,
\]
where the limit is directed by reverse inclusion and the
supremum runs over all right $\FF H$-modules $W$ satisfying
$0<\dim_\FF W<\infty$.
\end{cor}

\begin{proof}
If $\Gamma$ is finite, take $H=\{1\}$. Otherwise, fix an
RFRS subgroup $G\le_f\Gamma$ and put
$C_*=C_*(\widetilde X;\FF)$. Apply Lemma~\ref{labels}
with error $\eta>0$ to every differential matrix $A$ of
$C_*$ over $\FF G$. Write each resulting $G$-set as $G/K$
and let $H_0$ be the intersection of these $K$.

For $H\le_f H_0$ and $W$ as in the statement, put
\[
 V=W\otimes_{\FF H}\FF G
   =\bigoplus_{sH\in G/H}W\otimes s^{-1},
 \qquad d=\dim_\FF V=[G:H]\dim_\FF W.
\]
Choosing row coordinates on $V$ gives a representation
$u:G\to\mathrm{GL}_d(\FF)$ defined by $xu_g=x\cdot g$,
since $xu_{gh}=(xu_g)u_h$.

For each $G/K$ let $e_a$ project onto the sum $V_a$ of
the summands with $sK=a$. Since $s^{-1}g=(g^{-1}s)^{-1}$,
we have $V_a u_g=V_{g^{-1}a}$ and hence
$u_g e_a u_g^{-1}=e_{ga}$. Lemma~\ref{labels} applied to
$M_d(\FF)$ with normalized rank gives
\begin{equation}\label{eq:induced-rank}
     \left|\frac{\rk_\FF u(A)}d-\rk_{D_G}A\right|\le\eta.
\end{equation}

Under the identification
\[
 W\otimes_{\FF H}C_*\cong V\otimes_{\FF G}C_*,
\]
the differential corresponding to $A=(a_{ij})$ is right
multiplication by the block matrix $u(A)$, since
\[
 (x_i)_i\longmapsto
 \left(\sum_i x_i u(a_{ij})\right)_j=(x_i)_i u(A),
\]
where $u$ is extended $\FF$-linearly to $\FF G$.
Thus the normalized chain dimensions agree and the two
incident ranks differ by at most $\eta$ each, giving
\[
 \left|
 \frac{\dim_\FF H_j(X_H;W)}d-b_j^{(2)}(X_G;\FF)
 \right|\le 2\eta.
\]
Dividing by $[\Gamma:G]$ and taking the supremum over $W$
proves the claim, since $\eta>0$ was arbitrary.
\end{proof}

\begin{remark}
If $\Gamma$ is RFRS, the conclusion of
Corollary~\ref{limit} holds along any chain cofinal
among normal subgroups with finite solvable quotient.

Indeed, take $G=\Gamma$ in the proof of
Corollary~\ref{limit}. For each differential, the proof
of \cite[Theorem~7.1]{OS} allows us to choose the subgroup
$U$ in the proof of Lemma~\ref{labels} from a witnessing
RFRS chain. Thus $G/U$ is solvable. Moreover, for
$K=\ker(\phi\bmod N)$, the quotient
$U/\operatorname{core}_G(K)$ embeds in a finite product
of cyclic groups; hence $G/\operatorname{core}_G(K)$
is solvable. Intersecting these cores gives a normal
subgroup contained in $H_0$ with finite solvable quotient.

If the witnessing chain has $p$-power indices, taking
$N$ to be a sufficiently large power of $p$ shows that
cofinality in the pro-$p$ topology suffices.
\end{remark}

\printbibliography[heading=bibintoc, title={References}]

\end{document}